\documentclass[11pt]{article}
\usepackage[english]{babel}
\usepackage[T1]{fontenc}
\usepackage[utf8]{inputenc}
\usepackage{amsmath,amssymb,dsfont, float, bm}
\usepackage{amsmath,amssymb,amsfonts,amsthm,mathtools,mathrsfs,booktabs}
\usepackage{tikz,float}
\usepackage{pgfplots}
\pgfplotsset{compat=1.16}
\usepackage{authblk}

\usepackage{natbib}

\usepackage[colorlinks=true, citecolor=blue, urlcolor=blue]{hyperref}
\usepackage{newtxtext,newtxmath} 
\usepackage{mhchem} 
\usepackage{multirow}
\usepackage{bookmark}
\usepackage{booktabs}
\usepackage{booktabs,tabularx,array}
\usepackage{threeparttable}
\usepackage{xcolor}            
\usepackage[normalem]{ulem}    

\usepackage{algorithm}
\usepackage{algpseudocode}
\newcommand{\E}{\mathbb{E}}

\newcommand{\Prob}{\mathbb{P}}
\newcommand{\Logistic}{\operatorname{Logistic}}

\hypersetup{                 
colorlinks=true,
linkcolor=blue,
citecolor=blue,
anchorcolor=blue,
urlcolor=blue,
linktoc=page,
}
\usepackage[a4paper,margin=2.5cm]{geometry}

\newtheorem{theorem}{Theorem}

\newtheorem{example}{Example}[section]

\newtheorem{remark}{Remark}

\begin{document}

\title{\bf 
A class of closed-form estimators for the
Fr\'echet distribution based on logarithmic differences
}

 \author[]{Roberto Vila }
 \author[]{\, Felipe Quintino \thanks{Corresponding author: 
  rovig161@gmail.com}}
 \affil[]{Department of Statistics, University of
 	Bras\'ilia, 70910-900, Bras\'ilia, Brazil}
\setcounter{Maxaffil}{0}
\renewcommand\Affilfont{\itshape\small}

\maketitle
\begin{abstract}
The Fr\'echet distribution is widely used to model
heavy-tailed data and extreme events. Although several
estimation procedures have been proposed for its shape
and scale parameters, many require numerical solutions
of nonlinear equations or impose restrictions on the
parameter space. This paper develops a class of
closed-form estimators based on absolute differences
between logarithmic observations. The construction
exploits the fact that the difference between two
independent standard Gumbel random variables follows
a standard logistic distribution. This property leads
to a family of estimators for the shape parameter,
indexed by a positive real number, and a corresponding
family of estimators for the scale parameter, indexed
by a weighting parameter. Both estimators are available
in closed form for all positive values of the Fr\'echet
parameters. Their asymptotic representations are
derived using Hoeffding decompositions and the delta
method, and their joint asymptotic distribution is
established. We also characterize choices of the
weighting parameter that minimize the asymptotic
variance of the scale estimator or the determinant of
the joint asymptotic covariance matrix. A particular
case of the proposed class is shown to be asymptotically
equivalent to the logarithmic method of moments
estimators of \citet{NawaNadarajah2025}. We present a numerical study of the fractional pairwise log-difference (FPLD) estimator and compare it with existing estimators from the literature. 

\end{abstract}


\section{Introduction}
\label{sec:introduction}

The Fr\'echet distribution is an important model in
extreme value theory and is frequently used to describe
heavy-tailed phenomena. Applications include structural
engineering, extreme weather events, accelerated life
testing, athletics, reliability analysis, and other
areas in which unusually large observations play a
relevant role (see, for example, \citet{RamosEtAl2020} and the references therein). 

A random variable $X$ follows a two-parameter
Fr\'echet distribution, denoted by $X\sim\text{Fr\'echet}(\alpha,\lambda)$, if its probability density
function is
\begin{equation}
	\label{eq:frechet-density}
	f_X(x;\alpha,\lambda)
	=
	\alpha\lambda x^{-(\alpha+1)}
	\exp(-\lambda x^{-\alpha}),
	\quad x>0,
\end{equation}
where $\alpha>0$ is the shape parameter and
$\lambda>0$ is the scale parameter. The corresponding
distribution function is
\[
F_X(x;\alpha,\lambda)
=
\exp(-\lambda x^{-\alpha}),
\quad x>0.
\]

Several estimation procedures have been considered
for this distribution. These include maximum
likelihood \citep{Mann1984,RamosEtAl2020,NawaNadarajah2025}, the method of moments \citep{Mann1984,RamosEtAl2020,NawaNadarajah2025}, linearly based
estimators \citep{Mann1984}, probability weighted moments \citep{AbbasYincai2012}, $L$-moments \citep{Mohamed2017,Koyejo2020,RamosEtAl2020},
least squares \citep{MalekiDeiri2017,Mohamed2017,Koyejo2020}, weighted least squares \citep{MalekiDeiri2017}, percentile
methods \citep{MalekiDeiri2017}, maximum product of spacings \citep{Koyejo2020}, Bayesian
procedures \citep{AbbasYincai2012,NasirQudsiaAslam2015,
				NasirAslam2015,ReyadEtAl2016,Nasir2017,
				DikkoIsaac2018, GhanyAllah2021, AlJabouriTaee2023}, and asymptotically efficient closed form \cite{LeeHongKim2025}. An overview of these approaches and is given by
\citet{NawaNadarajah2025} (see also
\citet{RamosEtAl2020}).

Some of these procedures require numerical solutions
of nonlinear equations. In particular, the ordinary
method of moments requires $\alpha>2$, whereas the
closed-form $L$-moments estimators discussed in the
literature require $\alpha>1$. More recently,
\citet{NawaNadarajah2025} proposed closed-form
estimators based on the first two moments of the
logarithm of the observations. Their estimators are
applicable for all positive values of the parameters.
In the same year, \citet{LeeHongKim2025} proposed an asymptotically efficient closed-form estimator.

The purpose of this paper is to develop an alternative
class of closed-form estimators based on differences
between logarithmic observations. The main idea follows
from a useful property of the Fr\'echet distribution:
after a logarithmic transformation, the observations
have a Gumbel distribution, and the difference between
two independent Gumbel random variables has a
logistic distribution. This property eliminates the
scale parameter and permits the construction of
estimators for the shape parameter using absolute
moments of logarithmic differences.

The resulting class is indexed by $r>0$. A second
parameter, $a\in\mathbb{R}$, is introduced to construct
an estimator of the scale parameter through a weighted
combination of the minimum and maximum logarithmic
observations. Both estimators have closed forms and
are applicable throughout the parameter space.

The asymptotic properties of the proposed estimators
are derived using Hoeffding decompositions of
order-two U-statistics and the delta method. We
obtain asymptotic linear representations and establish
the joint asymptotic normality of the logarithms of
the estimators. We also derive expressions that
characterize the choices of $a$ minimizing the
asymptotic variance of the scale estimator and the
determinant of the joint asymptotic covariance matrix.
We propose a reference table for selecting the pair $(r,a)^\top$ based only on the sample size. This approach avoids the need for additional optimization procedures. We also present an extensive numerical study to validate the proposed framework by assessing its finite-sample performance, comparing the reference table with optimization-based tuning methods, and evaluating the FPLD estimator against several recent competitors from the literature.

{The paper is organized as follows. 
Section \ref{sec:estimators} introduces the proposed
estimators and derives their asymptotic properties.
Section \ref{sec:optimization} discusses the selection of the tuning parameters. 
Section \ref{sec:numerical} presents a numerical study of the FPLD estimator. 
Section \ref{sec:conclusion} presents concluding remarks.}


\section{The proposed estimators and their asymptotic
	properties}
\label{sec:estimators}

In this section, we introduce a new class of estimators for the Fréchet distribution and study their asymptotic properties.

\subsection{A logarithmic representation of the sample pairs}
\label{sec:representation}

Let $X\sim\text{Fr\'echet}(\alpha,\lambda)$.
Define
$
	\label{eq:gumbel-transformation}
	Y=\alpha\log(X)-\log(\lambda).
$
For every $y\in\mathbb{R}$,
\[
\begin{aligned}
	F_Y(y)
	=
	\Prob\left(
	X\leqslant
	\exp\left\{\frac{y+\log(\lambda)}{\alpha}\right\}
	\right)
	=
	\exp(-{\rm e}^{-y}).
\end{aligned}
\]
Therefore, $Y$ follows the standard Gumbel distribution, denoted by $Y\sim{\rm Gumbel(0,1)}$,
with density
\begin{equation}
	\label{eq:gumbel-density}
	f_Y(y)={\rm e}^{-y}\exp(-{\rm e}^{-y}),
	\quad y\in\mathbb{R}.
\end{equation}
Equivalently,
\begin{equation}
	\label{eq:log-representation}
	\log(X)=\frac{\log(\lambda)+Y}{\alpha}.
\end{equation}

Let $X_1\sim\text{Fr\'echet}(\alpha,\lambda)$ and $X_2\sim\text{Fr\'echet}(\alpha,\lambda)$ be independent random
variables, and define
$
Y_i=\alpha\log(X_i)-\log(\lambda),
\ i=1,2.
$
Since $Y_1\sim{\rm Gumbel(0,1)}$ and $Y_2\sim{\rm Gumbel(0,1)}$ are independent random variables, their difference has a standard
logistic distribution, denoted by $Y_1-Y_2\sim\Logistic(0,1)$. Hence,
\begin{equation}
	\label{eq:logistic-difference}
		\alpha\{\log(X_1)-\log(X_2)\}
		\sim\Logistic(0,1).
\end{equation}

The absolute moments of a standard logistic random
variable are
\begin{equation}
	\label{eq:logistic-moment}
	\E[|Y_1-Y_2|^r]
	=
	2\Gamma(r+1)
	\sum_{j=1}^{\infty}
	\frac{(-1)^{j-1}}{j^r},
	\quad r>0.
\end{equation}
This identity is the basis for the proposed estimator
of the shape parameter.

\subsection{Estimation of the shape parameter}

Let $X_1,\ldots,X_n$ be a random sample from
\eqref{eq:frechet-density}. For $r>0$, consider the
order-two U-statistic
\begin{equation}
	\label{eq:Unr}
	U_{n,r}
	\coloneqq
	\frac{1}{\binom{n}{2}}
	\sum_{1\leqslant i<j\leqslant n}
	|\log(X_i)-\log(X_j)|^r.
\end{equation}
Since $X_1,\ldots,X_n$ are independent and identically distributed
(i.i.d.) random variables, by \eqref{eq:logistic-difference} and
\eqref{eq:logistic-moment}, 
\[
\E[U_{n,r}]
=
\E[|\log(X_1)-\log(X_2)|^r]
=
\frac{2\Gamma(r+1)}{\alpha^r}
\sum_{j=1}^{\infty}
\frac{(-1)^{j-1}}{j^r}.
\]
In particular, this expectation depends on the shape
parameter $\alpha$, but not on the scale parameter
$\lambda$. This property motivates the use of
$U_{n,r}$ to construct an estimator of $\alpha$.
Equating its theoretical expectation to the observed
statistic and solving for $\alpha$ leads to
\begin{equation}
	\label{eq:alpha-estimator}
	\widehat{\alpha}_r
	=
	\left[
	\frac{
		2\Gamma(r+1)
		\sum_{j=1}^{\infty}
		\frac{(-1)^{j-1}}{j^r}
	}{
		U_{n,r}
	}
	\right]^{1/r}.
\end{equation}
The estimator is available in closed form for every
$r>0$ and does not impose restrictions on the
parameter $\alpha$.

\subsection{Asymptotic representation}

We next derive the asymptotic linear representation
of $\log(\widehat{\alpha}_r)$ as $n\to\infty$.
Recall
that
$
Y_i=\alpha\log(X_i)-\log(\lambda),
$
where $Y_1,\ldots,Y_n$ are independent standard Gumbel
random variables. Consequently,
$
\alpha[\log(X_i)-\log(X_j)]=Y_i-Y_j,
$
and hence
\[
\alpha^r U_{n,r}
=
\frac{1}{\binom{n}{2}}
\sum_{1\leqslant i<j\leqslant n}
|Y_i-Y_j|^r.
\]
Thus, the asymptotic behavior of $\alpha^r U_{n,r}$
can be investigated through the U-statistic with
kernel $h(y_1,y_2)=|y_1-y_2|^r$, based on the standard
Gumbel sample.

Let
\begin{equation}
	\label{eq:vr}
	v_r(y)\coloneqq\E[|y-Y_2|^r],
	\quad 
	Y_2\sim{\rm Gumbel(0,1)}.
\end{equation}
The first- and second-order Hoeffding projections of the kernel 
$h(y_1,y_2)=|y_1-y_2|^r$
are given by
\begin{align}\label{eq:hoe-Ur-0}
h_1(y)
\coloneqq
\E[h(y,Y_2)]-\E[h(Y_1,Y_2)]
=
\E[|y-Y_2|^r]-\E[|Y_1-Y_2|^r]
\stackrel{\eqref{eq:logistic-moment}}{=}
v_r(y)-
2\Gamma(r+1)
\sum_{j=1}^{\infty}
\frac{(-1)^{j-1}}{j^r}
\end{align}
and, by \eqref{eq:logistic-moment} and \eqref{eq:hoe-Ur-0},
\begin{align}
h_2(y_1,y_2)
&\coloneqq
h(y_1,y_2)
-
\mathbb{E}[h(Y_1,Y_2)]
-
h_1(y_1)
-
h_1(y_2)
\nonumber
\\[0,2cm]
&=
	|y_1-y_2|^r-v_r(y_1)-v_r(y_2)
+
2\Gamma(r+1)
\sum_{j=1}^{\infty}
\frac{(-1)^{j-1}}{j^r},
\end{align}
respectively.

Notice that both first-order projections, $h_1(Y_1)$ and $h_1(Y_2)$, are centered, since
\[
\begin{aligned}
	&\E[h_1(Y_1)]
	=
	\E\left[\E[|Y_1-Y_2|^r\mid Y_1]\right]
	-\E[|Y_1-Y_2|^r]
	=
	\E[|Y_1-Y_2|^r]
	-\E[|Y_1-Y_2|^r]
	=0,
\end{aligned}
\]
where the second equality follows from the law of
iterated expectations. The proof that $\E[h_1(Y_2)]=0$ follows analogously.

Moreover, the conditional expectation of $h_2(Y_1,Y_2)$ given either $Y_1$ or
$Y_2$ is zero, since
\begin{align*}
	\E\left[
	h_2(Y_1,Y_2)
	\mid Y_1
	\right]
	&=
	\E[h(Y_1,Y_2)\mid Y_1]
	-
	\mathbb{E}[h(Y_1,Y_2)]
	-
	h_1(Y_1)
	-
	\E[h_1(Y_2)]
	\\
	&=
	\E[|Y_1-Y_2|^r\mid Y_1]
	-
	\E[|Y_1-Y_2|^r]
	-
	v_r(Y_1)
+
2\Gamma(r+1)
\sum_{j=1}^{\infty}
\frac{(-1)^{j-1}}{j^r}
	=0,
\end{align*}
where we used the identities
$$\E[h_1(Y_2)]=0,$$
$$\E[|Y_1-Y_2|^r\mid Y_1]
=
v_r(Y_1),$$
and 
$$
\E[|Y_1-Y_2|^r]
\stackrel{\eqref{eq:logistic-moment}}{=}
2\Gamma(r+1)
\sum_{j=1}^{\infty}
\frac{(-1)^{j-1}}{j^r}.
$$

The Hoeffding decomposition expresses the order-two
U-statistic $\alpha^r U_{n,r}$ as the sum of its
expectation, the contribution of the first-order
projections, and the contribution of the second-order
projection,
that is,
\begin{align}\label{eq:hoe-Ur-1}
	\alpha^r U_{n,r}
	=
	\mathbb{E}[|Y_1-Y_2|^r]
	+
	\frac{1}{\binom{n}{2}}
\sum_{1\leqslant i<j\leqslant n}
[h_1(Y_i)+h_1(Y_j)]
	+
	R_{n,r},
	\quad
	R_{n,r}
	\coloneqq 
	\frac{1}{\binom{n}{2}}
	\sum_{1\leqslant i<j\leqslant n}h_2(Y_i,Y_j).
\end{align}
Since the second-order projection
has conditional expectation zero, {the variance of $R_{n,r}$}
is of order $O(n^{-2})$, namely, $${\rm Var}(R_{n,r})=[2/n(n-1)]\mathbb{E}[h_2^2(Y_1,Y_2)]=O(n^{-2}).$$ Consequently, by {Chebyshev's} inequality,
$R_{n,r}=O_p(n^{-1})=o_p(n^{-1/2})$, that is, $
\sqrt{n}\,R_{n,r}\xrightarrow{p}0
$. 

Observe that each term $h_1(Y_i)$ in the first-order contribution appears exactly $n-1$ times in the sum over all pairs, since it is included in every pair containing $Y_i$. Thus, 
\[
\begin{aligned}
	\frac{1}{\binom{n}{2}}
	\sum_{1\leqslant i<j\leqslant n}
	[h_1(Y_i)+h_1(Y_j)]
	=
	\frac{n-1}{\binom{n}{2}}
	\sum_{i=1}^n h_1(Y_i)
	=
	\frac{2}{n}\sum_{i=1}^n h_1(Y_i).
\end{aligned}
\]
Replacing \eqref{eq:logistic-moment}, \eqref{eq:hoe-Ur-0} and the above identity into \eqref{eq:hoe-Ur-1} gives
\begin{align}
	\label{eq:hoe-Ur}
	\alpha^r U_{n,r}
	=
	2\Gamma(r+1)
	\sum_{j=1}^{\infty}
	\frac{(-1)^{j-1}}{j^r}
	+
	\frac{2}{n}\sum_{i=1}^n
	\left[
	v_r(Y_i)-
	2\Gamma(r+1)
	\sum_{j=1}^{\infty}
	\frac{(-1)^{j-1}}{j^r}
	\right]
	+
	R_{n,r},
\end{align}
where $R_{n,r}=o_p(n^{-1/2})$.

Applying the delta method to
\[
g(u)=\frac{1}{r}
\left\{
\log\left(
2\Gamma(r+1)
\sum_{j=1}^{\infty}
\frac{(-1)^{j-1}}{j^r}
\right)
-\log(u)
\right\}
\]
at
$
u=
2\Gamma(r+1)
\sum_{j=1}^{\infty}
{(-1)^{j-1}}/{j^r},
$
we obtain
\[
g'(u)=-\frac{1}{ru}
=
-\frac{1}{
	2r\Gamma(r+1)
	\sum_{j=1}^{\infty}
	\frac{(-1)^{j-1}}{j^r}
}.
\]
To make the expansion explicit, note that
$
\log(\widehat{\alpha}_r)-\log(\alpha)
=
g(\alpha^r U_{n,r}),
$
and that $g(u)=0$ at the point around which the
expansion is performed. A first-order Taylor expansion
therefore yields
\[
\begin{aligned}
	\log(\widehat{\alpha}_r)-\log(\alpha)
	={}&
	-\frac{
		\alpha^r U_{n,r}-
		2\Gamma(r+1)
		\sum_{j=1}^{\infty}
		\frac{(-1)^{j-1}}{j^r}
	}{
		2r\Gamma(r+1)
		\sum_{j=1}^{\infty}
		\frac{(-1)^{j-1}}{j^r}
	}
	+
	o_p(n^{-1/2}).
\end{aligned}
\]
Finally, substituting the Hoeffding decomposition
in \eqref{eq:hoe-Ur}, the constant terms cancel,
and the factor $2$ in the first-order projection
cancels with the factor $2$ in the denominator.
Consequently,
\[
\begin{aligned}
	\log(\widehat{\alpha}_r)-\log(\alpha)
	=
	-\frac{1}{
		r\Gamma(r+1)
		\sum_{j=1}^{\infty}
		\frac{(-1)^{j-1}}{j^r}
	} \, 
	\frac{1}{n}\sum_{i=1}^n
	\left[
	v_r(Y_i)-
	2\Gamma(r+1)
	\sum_{j=1}^{\infty}
	\frac{(-1)^{j-1}}{j^r}
	\right]
	+
	o_p(n^{-1/2}).
\end{aligned}
\]
This gives the asymptotic linear representation
\begin{equation}
	\label{eq:alpha-expansion}
	\log(\widehat{\alpha}_r)-\log(\alpha)
	=
	\frac{1}{n}\sum_{i=1}^n\phi_r(Y_i)
	+o_p(n^{-1/2}),
\end{equation}
where
\begin{equation}
	\label{eq:phi}
	\phi_r(y)
	\coloneqq
	-\frac{
		v_r(y)-
		2\Gamma(r+1)
		\sum_{j=1}^{\infty}
		\frac{(-1)^{j-1}}{j^r}
	}{
		r\Gamma(r+1)
		\sum_{j=1}^{\infty}
		\frac{(-1)^{j-1}}{j^r}
	}.
\end{equation}
By construction and the law of iterated expectations,
$
\E[\phi_r(Y_1)]=0.
$

\subsection{Estimation of the scale parameter}

For $a\in\mathbb{R}$, define the symmetric kernel
\begin{align}
	\label{eq:ha}
	h_a(x_1,x_2)
	\coloneqq
	a\log(\min\{x_1,x_2\})
	+
	(1-a)\log(\max\{x_1,x_2\}),
\end{align}
and the corresponding U-statistic
\begin{equation}
	\label{eq:Vna}
	V_{n,a}
	\coloneqq
	\frac{1}{\binom{n}{2}}
	\sum_{1\leqslant i<j\leqslant n}
	h_a(X_i,X_j).
\end{equation}
The parameter $a$ determines the relative contributions
of the smaller and larger observations in each pair.
In particular, different choices of $a$ provide
different combinations of the two order statistics
for estimating the scale parameter.

Since the logarithm is an increasing function, the
minimum and maximum of two observations are preserved
under the logarithmic transformation. Thus, using
\eqref{eq:log-representation}, we have
$
	\log(\min\{X_1,X_2\})
	=
	[{\log(\lambda)+\min\{Y_1,Y_2\}}]/{\alpha},
	\
	\log(\max\{X_1,X_2\})
	=
	[{\log(\lambda)+\max\{Y_1,Y_2\}}]/{\alpha}.
$
Consequently,
\[
\begin{aligned}
	h_a(X_1,X_2)
	=
	\frac{\log(\lambda)}{\alpha}
	+
	\frac{1}{\alpha}
	\left[
	a\min\{Y_1,Y_2\}
	+
	(1-a)
	\max\{Y_1,Y_2\}
	\right].
\end{aligned}
\]
For independent standard Gumbel random variables $Y_1$ and $Y_2$,
$
\E[\min\{Y_1,Y_2\}]=\gamma-\log(2),
\ 
\E[\max\{Y_1,Y_2\}]=\gamma+\log(2),
$
where $\gamma$ denotes the Euler--Mascheroni
constant. Therefore,
\begin{align}\label{exph_a}
	\E[h_a(X_1,X_2)]
	=
	\frac{\log(\lambda)+\gamma+(1-2a)\log(2)}
	{\alpha}.
\end{align}
Since $X_1,\ldots,X_n$ are i.i.d. and  $V_{n,a}$ is an average of terms with the same
expectation, we obtain
\begin{equation}
	\label{eq:EVna}
	\E[V_{n,a}]
	=
	\frac{\log(\lambda)+\gamma+(1-2a)\log(2)}
	{\alpha}.
\end{equation}

Equating \eqref{eq:EVna} to the observed statistic
and replacing $\alpha$ by $\widehat{\alpha}_r$
leads to the closed-form estimator
\begin{equation}
	\label{eq:lambda-estimator}
	\widehat{\lambda}_{a,r}
	=
	\exp\left\{
	\widehat{\alpha}_rV_{n,a}
	-\gamma-(1-2a)\log(2)
	\right\}.
\end{equation}

\subsection{Asymptotic representation}

To derive the  asymptotic linear representation
of $\log(\widehat{\lambda}_{a,r})$ as $n\to\infty$, define
\begin{equation}
	\label{eq:ma}
	m_a(y)
	\coloneqq
	\E\left[
	a\min\{y,Y_2\}+(1-a)\max\{y,Y_2\}
	\right],
		\quad 
	Y_2\sim{\rm Gumbel(0,1)}.
\end{equation}
The function $m_a(y)$ is the conditional expectation
of the Gumbel-scale component of the kernel, given
that one of its arguments is equal to $y$. More
precisely, using the representation of $h_a$ in terms
of the standard Gumbel variables, we obtain
\begin{align}\label{exph_a1}
	\E[h_a(X_1,X_2)\mid Y_1=y]
	=
	\frac{\log(\lambda)}{\alpha}
	+\frac{1}{\alpha} \, 
	\E\left[
	a\min\{y,Y_2\}+(1-a)\max\{y,Y_2\}
	\right]
	=
	\frac{\log(\lambda)+m_a(y)}{\alpha}.
\end{align}
The first-order Hoeffding projection is obtained by
subtracting the unconditional expectation from this
conditional expectation. Hence, by \eqref{exph_a1} and \eqref{exph_a},
\begin{align}\label{exph_ab}
	h_{a,1}(y)
	\coloneqq
	\E[h_a(X_1,X_2)\mid Y_1=y]
	-\E[h_a(X_1,X_2)]
	=
	\frac{1}{\alpha}
	\left[
	m_a(y)-\gamma-(1-2a)\log(2)
	\right].
\end{align}
As expected, this projection is centered. Indeed,
by the law of iterated expectations,
\[
\begin{aligned}
	\E[m_a(Y_1)]
	=
	\E\left[
	a\min\{Y_1,Y_2\}+(1-a)\max\{Y_1,Y_2\}
	\right]
	=
	\gamma+(1-2a)\log(2),
\end{aligned}
\]
which implies $\E[h_{a,1}(Y_1)]=0$.

The Hoeffding decomposition of $V_{n,a}$ consists
of its expectation, the average of the first-order
projections, and a degenerate second-order remainder.
As in the previous subsection, each observation
appears in exactly $n-1$ pairs. Therefore, the
contribution of the first-order projections is
\begin{align}\label{sum-d}
	\frac{1}{\binom{n}{2}}
	\sum_{1\leqslant i<j\leqslant n}
	[h_{a,1}(Y_i)+h_{a,1}(Y_j)]
	=
	\frac{2}{n}\sum_{i=1}^n h_{a,1}(Y_i)
	\stackrel{\eqref{exph_ab}}{=}
		\frac{2}{n\alpha}\sum_{i=1}^n
	\left[
	m_a(Y_i)-\gamma-(1-2a)\log(2)
	\right].
\end{align}
The second-order kernel is obtained by subtracting the expectation and the two first-order projections from the original kernel. By \eqref{exph_a} and \eqref{exph_ab}, it can be expressed as
\begin{align*}
	h_{a,2}(Y_i,Y_j)
	&\coloneqq
	h_a(X_i,X_j)
	-
	\mathbb{E}[h_a(X_1,X_2)]
	-
	h_{a,1}(Y_i)
	-
	h_{a,1}(Y_j)
	\\[0,2cm]
	&=
		\frac{1}{\alpha}\left[
	a\min\{Y_i,Y_j\}+(1-a)\max\{Y_i,Y_j\}
	-
	m_a(Y_i)
	-
	m_a(Y_j)
	+
	\gamma+(1-2a)\log(2)
	\right].
\end{align*}
Its conditional expectation given either $Y_i$ or
$Y_j$ is zero. For example, conditioning on $Y_i$,
the conditional expectation of the expression inside
the brackets is
\begin{align*}
	\E[
h_{a,2}(Y_i,Y_j)
	\mid
	Y_i
	]
	=
	{\frac{1}{\alpha}\big[}
	m_a(Y_i)-m_a(Y_i)-\E[m_a(Y_j)]
	+
	\gamma+(1-2a)\log(2){\big]}=0.
\end{align*}
The same conclusion follows when conditioning on
$Y_j$. Thus, the second-order kernel is degenerate.
Furthermore, since the standard Gumbel distribution
has finite moments of every positive order, this
kernel has a finite second moment for every fixed
$a\in\mathbb{R}$. Consequently, its contribution to
the U-statistic is $O_p(n^{-1})$, and hence
$o_p(n^{-1/2})$. We therefore obtain, by \eqref{exph_a} and \eqref{sum-d}, 
\begin{align}
	\label{eq:hoe-Vna}
	V_{n,a}
	&=
			\mathbb{E}[h_a(X_1,X_2)]
	+\frac{2}{n}\sum_{i=1}^n h_{a,1}(Y_i)
	+
	\frac{1}{\binom{n}{2}}
	\sum_{1\leqslant i<j\leqslant n}
	h_{a,2}(Y_i,Y_j)
	\nonumber
	\\[0,2cm]
	&=
	\frac{\log(\lambda)+\gamma+(1-2a)\log(2)}
	{\alpha}
	+
	\frac{2}{n\alpha}\sum_{i=1}^n
	\left[
	m_a(Y_i)-\gamma-(1-2a)\log(2)
	\right]
	+
	o_p(n^{-1/2}).
\end{align}

We now combine this representation with the
asymptotic expansion of $\widehat{\alpha}_r$ obtained
in \eqref{eq:alpha-expansion}. In particular,
\[
\log(\widehat{\alpha}_r)-\log(\alpha)
=
\frac{1}{n}\sum_{i=1}^n\phi_r(Y_i)
+o_p(n^{-1/2}).
\]
Exponentiating both sides and using the first-order
Taylor expansion of the exponential function around
zero gives
\begin{align}\label{expans-1}
	\frac{\widehat{\alpha}_r}{\alpha}
	=
	\exp\left\{
	\frac{1}{n}\sum_{i=1}^n\phi_r(Y_i)
	+o_p(n^{-1/2})
	\right\}
	=
	1+\frac{1}{n}\sum_{i=1}^n\phi_r(Y_i)
	+o_p(n^{-1/2}).
\end{align}
The last equality follows because the average of the
centered i.i.d. variables $\phi_r(Y_i)$ is
$O_p(n^{-1/2})$, so its squared contribution is
$O_p(n^{-1})$ and is negligible at the
$n^{-1/2}$ scale.

From \eqref{eq:lambda-estimator}, we have
\begin{align}\label{id-log}
\log(\widehat{\lambda}_{a,r})-\log(\lambda)
=
\widehat{\alpha}_rV_{n,a}
-\log(\lambda)
-\gamma-(1-2a)\log(2).
\end{align}
Using
$
\widehat{\alpha}_rV_{n,a}
=
\alpha\left({\widehat{\alpha}_r}/{\alpha}\right)
V_{n,a},
$
and substituting the preceding expansions \eqref{eq:hoe-Vna} and \eqref{expans-1}, we obtain
\[
\begin{aligned}
	\widehat{\alpha}_rV_{n,a}
	&=
	\alpha
	\left[
	1+\frac{1}{n}\sum_{i=1}^n\phi_r(Y_i)
	+o_p(n^{-1/2})
	\right]
	\\[0,2cm]
	&\times
	\left\{
	\frac{\log(\lambda)+\gamma+(1-2a)\log(2)}
	{\alpha}\right.
	\left.
	+\frac{2}{n\alpha}\sum_{i=1}^n
	[m_a(Y_i)-\gamma-(1-2a)\log(2)]
	+o_p(n^{-1/2})
	\right\}.
\end{aligned}
\]
When multiplying these expressions, the product
of the two first-order stochastic terms is
$O_p(n^{-1})$ and therefore negligible at the
$n^{-1/2}$ scale. It follows that
\[
\begin{aligned}
	\widehat{\alpha}_rV_{n,a}
	&=
	\log(\lambda)+\gamma+(1-2a)\log(2)
	\\[0,2cm]
	&+
	\frac{2}{n}\sum_{i=1}^n
	[m_a(Y_i)-\gamma-(1-2a)\log(2)]
	+
	\frac{\log(\lambda)+\gamma+(1-2a)\log(2)}
	{n}
	\sum_{i=1}^n\phi_r(Y_i)
	+o_p(n^{-1/2}).
\end{aligned}
\]
Substituting this expression into the logarithm of
the estimator \eqref{id-log}, the constant terms cancel, yielding
\begin{equation}
	\label{eq:lambda-expansion}
	\log(\widehat{\lambda}_{a,r})-\log(\lambda)
	=
	\frac{1}{n}\sum_{i=1}^n\psi_{a,r}(Y_i)
	+o_p(n^{-1/2}),
\end{equation}
where
\begin{align}
	\label{eq:psi}
	\psi_{a,r}(y)
	\coloneqq 
	2\left[
	m_a(y)-\gamma-(1-2a)\log(2)
	\right]
	+
	\left[
	\log(\lambda)+\gamma+(1-2a)\log(2)
	\right]\phi_r(y).
\end{align}
Notice that both terms in $\psi_{a,r}(Y)$ are
centered. Indeed, we have already established that
$$
\E[m_a(Y)]
=
\gamma+(1-2a)\log(2)
$$
and, by \eqref{eq:alpha-expansion},
$
\E[\phi_r(Y)]=0.
$
Therefore,
$
\E[\psi_{a,r}(Y)]=0.
$

\subsection{Joint asymptotic distribution}

The expansions \eqref{eq:alpha-expansion} and
\eqref{eq:lambda-expansion}, together with the
multivariate central limit theorem, establish the
following result.

\begin{theorem}
	\label{thm:joint-asymptotic}
	For every fixed $r>0$ and $a\in\mathbb{R}$,
	\[
	\sqrt{n}
	\begin{pmatrix}
		\log(\widehat{\alpha}_r)-\log(\alpha)
		\\[0,2cm]
		\log(\widehat{\lambda}_{a,r})-\log(\lambda)
	\end{pmatrix}
	\xrightarrow{d}
	N_2\left(
	\begin{pmatrix}0\\[0,2cm] 0\end{pmatrix},
	\boldsymbol{\Sigma}_{{a,r}}
	\right),
	\]
	where $	\xrightarrow{d}$ denotes convergence in distribution and
	\begin{equation}
		\label{eq:asymptotic-covariance}
			\boldsymbol{\Sigma}_{{a,r}}
			=
			\begin{pmatrix}
				\E[\phi_r(Y)^2]
				&
				{\E[\phi_r(Y)\psi_{a,r}(Y)]}
				\\[3mm]
				{\E[\phi_r(Y)\psi_{a,r}(Y)]}
				&
				{\E[\psi_{a,r}(Y)^2]}
			\end{pmatrix},
			 \quad Y\sim{\rm Gumbel}(0,1).
	\end{equation}
\end{theorem}

\begin{proof}
	By \eqref{eq:alpha-expansion} and
	\eqref{eq:lambda-expansion},
	\[
	\begin{aligned}
		\sqrt{n}
		\begin{pmatrix}
			\log(\widehat{\alpha}_r)-\log(\alpha)\\[0,2cm]
			\log(\widehat{\lambda}_{a,r})-\log(\lambda)
		\end{pmatrix}
		=
		\frac{1}{\sqrt{n}}\sum_{i=1}^n
		\begin{pmatrix}
			\phi_r(Y_i)\\[0,2cm]
			{\psi_{a,r}(Y_i)}
		\end{pmatrix}
		+o_p(1).
	\end{aligned}
	\]
	The summands are independent and identically distributed,
	have zero mean and finite second moments. Indeed, the
	Gumbel distribution has finite moments of every positive
	order, and the kernels considered above have finite
	second moments for every fixed $r>0$ and
	$a\in\mathbb{R}$. The multivariate central limit theorem
	and Slutsky's theorem complete the proof.
\end{proof}

\section{Choice of the tuning parameters}
\label{sec:optimization}

\subsection{Choice of $a$ for scale estimation}
\label{Choice of a for scale estimation}

We first consider the choice of $a$ that minimizes
the asymptotic variance of
$\log(\widehat{\lambda}_{a,r})$ for a fixed value of
$r$. Since this variance is proportional to
$\E[\psi_{a,r}(Y)^2]$, where $\psi_{a,r}(y)$ is as given in \eqref{eq:psi}, the problem is to minimize
this expectation with respect to $a$.

Define
\begin{align}
	\label{eq:psi-zero}
	\psi_{0,r}(y)
	\coloneqq
	2\{\E[\max(y,Y_2)]-\gamma-\log(2)\}
	+
	[\log(\lambda)+\gamma+\log(2)]\phi_r(y)
\end{align}
and
\begin{align}
	\label{eq:psi-dot}
	\dot{\psi}_r(y)
	\coloneqq
	2\left\{
	\E[\min(y,Y_2)-\max(y,Y_2)]
	+2\log(2)
	\right\}
	-
	2\log(2)\phi_r(y).
\end{align}
Then
\[
\psi_{a,r}(y)=\psi_{0,r}(y)+a\dot{\psi}_r(y).
\]
It follows that
\[
\begin{aligned}
	\E[\psi_{a,r}(Y)^2]
	=
	\E[\psi_{0,r}(Y)^2]
	+
	2a\E[\psi_{0,r}(Y)\dot{\psi}_r(Y)]
	+a^2\E[\dot{\psi}_r(Y)^2].
\end{aligned}
\]
Differentiating with respect to $a$ gives the
unrestricted minimizer
\begin{equation}
	\label{eq:a-scale-opt}
		a_{\mathrm{scale}}^*(r,\lambda)
		=
		-\frac{
			\E[\psi_{0,r}(Y)\dot{\psi}_r(Y)]
		}{
			\E[\dot{\psi}_r(Y)^2]
		},
\end{equation}
provided that $\E[\dot{\psi}_r(Y)^2]>0$.
The second derivative is
$2\E[\dot{\psi}_r(Y)^2]>0$, so this is the global
minimum.

If $a$ is restricted to $[0,1]$, the constrained
minimizer is obtained by projecting the value in
\eqref{eq:a-scale-opt} onto this interval.

\subsection{Joint optimization of the two estimators}

Alternatively, one may seek to minimize the determinant
of the joint asymptotic covariance matrix
\eqref{eq:asymptotic-covariance}. Since the determinant
is proportional to
\[
\begin{aligned}
	\E[\phi_r(Y)^2]\E[\psi_{a,r}(Y)^2]
	-
	\{\E[\phi_r(Y)\psi_{a,r}(Y)]\}^2,
\end{aligned}
\]
the linear representation of $\psi_{a,r}$ in $a$
allows an explicit solution.

Differentiating with respect to $a$ gives
\begin{equation}
	\label{eq:a-joint-opt}
			a_{\mathrm{joint}}^*(r,\lambda)
			=
			\frac{
				\E[\phi_r(Y)\psi_{0,r}(Y)]
				\E[\phi_r(Y)\dot{\psi}_r(Y)]
			-
				\E[\phi_r(Y)^2]
				\E[\psi_{0,r}(Y)\dot{\psi}_r(Y)]
			}
		{
			\E[\phi_r(Y)^2]\E[\dot{\psi}_r(Y)^2]
			-
			\{\E[\phi_r(Y)\dot{\psi}_r(Y)]\}^2
		},
\end{equation}
provided that the denominator is positive.

The values $a_{\mathrm{scale}}^*(r,\lambda)$ and
$a_{\mathrm{joint}}^*(r,\lambda)$ need not coincide.
The first minimizes the marginal asymptotic variance
of the scale estimator, whereas the second minimizes
the determinant of the joint covariance matrix.

\subsection{Choice of $r$ for shape estimation}
\label{Choice of r for shape estimation}

The asymptotic variance of
$\log(\widehat{\alpha}_r)$ is
$\E[\phi_r(Y)^2]/n$.
Therefore, the optimal value of $r$ for shape
estimation is characterized by
\begin{equation}
	\label{eq:r-opt}
		r_\alpha^*
		=
		\underset{r>0}{\arg\min}\;
		\E[\phi_r(Y)^2].
\end{equation}
This optimization does not depend on $\alpha$ or
$\lambda$.

A convenient integral representation follows by
noting that $T={\rm e}^{-Y}$ has a standard exponential
distribution. Thus,
\[
v_r(-\log s)
=
\int_0^\infty
\left|\log\left(\frac{t}{s}\right)\right|^r
{\rm e}^{-t}\,{\rm d}t.
\]
Consequently,
\begin{align}
	\label{eq:integral-variance}
	\E[\phi_r(Y)^2]
	=
	\frac{1}{
		r^2\Gamma(r+1)^2
		\left[
		\sum_{j=1}^{\infty}
		\frac{(-1)^{j-1}}{j^r}
		\right]^2}
	\int_0^\infty
	\left[
	\int_0^\infty
	\left|\log\left(\frac{t}{s}\right)\right|^r
	{\rm e}^{-t}\,{\rm d}t
	-
	2\Gamma(r+1)
	\sum_{j=1}^{\infty}
	\frac{(-1)^{j-1}}{j^r}
	\right]^2
	{\rm e}^{-s}\,{\rm d}s.
\end{align}
This expression can be used for numerical integration
and one-dimensional optimization. {In general,
the minimizer need not be $r=2$.}

The proposed class FPLD is closely related to the logarithmic
method of moments estimators of
\citet{NawaNadarajah2025}. To make this connection
explicit, in the next example, we consider $r=2$.

\begin{example}[The particular case $r=2$]
For $r=2$,
\[
2\Gamma(3)
\sum_{j=1}^{\infty}
\frac{(-1)^{j-1}}{j^2}
=
\frac{\pi^2}{3}.
\]
Moreover,
\[
v_2(y)
=
\E[(y-Y_2)^2]
=
(y-\gamma)^2+\frac{\pi^2}{6}.
\]
Hence,
\[
\phi_2(y)
=
-\frac{3}{\pi^2}
\left[
(y-\gamma)^2-\frac{\pi^2}{6}
\right].
\]
Using the second and fourth central moments of the
standard Gumbel distribution,
\[
\E[(Y-\gamma)^2]=\frac{\pi^2}{6},
\quad
\E[(Y-\gamma)^4]=\frac{3\pi^4}{20},
\]
we obtain
\begin{equation}
	\label{eq:variance-r2}
		\E[\phi_2(Y)^2]=\frac{11}{10}.
\end{equation}

Thus,
\[
\sqrt{n}
[\log(\widehat{\alpha}_2)-\log(\alpha)]
\xrightarrow{d}
N\left(0,\frac{11}{10}\right).
\]

Let
\[
S_n^2
=
\frac{1}{n}\sum_{i=1}^n
[\log(X_i)-\overline{\log(X)}]^2.
\]
The identity
\[
\sum_{1\leqslant i<j\leqslant n}
[\log(X_i)-\log(X_j)]^2
=
n\sum_{i=1}^n
[\log(X_i)-\overline{\log(X)}]^2
\]
implies
\[
U_{n,2}=\frac{2n}{n-1} \, S_n^2.
\]
Therefore,
\begin{equation}
	\label{eq:alpha-equivalence}
		\widehat{\alpha}_2
		=
		\sqrt{\frac{n-1}{n}}\,
		\frac{\pi}{\sqrt{6S_n^2}}.
\end{equation}
The logarithmic moment estimator of
\citet{NawaNadarajah2025} is
\[
\widehat{\alpha}_{\mathrm{LM}}
=
\frac{\pi}{\sqrt{6S_n^2}}.
\]
Thus, the proposed estimator for $r=2$ differs from
the logarithmic moment estimator by the finite-sample
factor $\sqrt{(n-1)/n}$ and is asymptotically
equivalent to it.

For $a=1/2$, the scale statistic simplifies to
\[
\begin{aligned}
	V_{n,1/2}
	=
	{1\over \binom{n}{2}}
	\sum_{1\leqslant i<j\leqslant n}
	\frac{\log(X_i)+\log(X_j)}{2}
	=
	\frac{1}{n}\sum_{i=1}^n\log(X_i)
	=
	\overline{\log(X)}.
\end{aligned}
\]
Consequently,
\[
\widehat{\lambda}_{1/2,2}
=
\exp\left\{
\widehat{\alpha}_2\overline{\log(X)}-\gamma
\right\}.
\]
This estimator is also asymptotically equivalent to
the logarithmic moment estimator of the scale
parameter in \citet{NawaNadarajah2025}.

The case $(a,r)^\top=(1/2,2)^\top$ therefore provides a
connection between the proposed class and the
logarithmic moment estimators, while other choices
of $a$ and $r$ lead to alternative estimators.
\end{example}

\subsection{A reference table based only on the sample size}
\label{sec:reference-table}

The criteria in Sections \ref{Choice of a for scale estimation}--\ref{Choice of r for shape estimation} are asymptotic, and
their minimizers must be evaluated numerically.
Moreover, $a_{\mathrm{scale}}^*(r,\lambda)$ in
\eqref{eq:a-scale-opt} depends on the unknown
parameter $\lambda$. Then, that a plug-in step would be
needed.

In this subsection, we show that, after a
suitable choice of the target quantity, the
finite-sample distribution of the estimation errors does
not depend on $(\alpha,\lambda)$. The tuning parameters
can then be computed once for each sample size $n$ and
tabulated. With the tabulated values, the FPLD estimator
$(\widehat{\alpha}_r, \widehat{\lambda}_{a,r})$ is
obtained without any numerical optimization.

Consider the usual parametrization of the Fréchet CDF
$$F_X(x;\alpha,\lambda)=\exp\left\{-\left({x\over\sigma}\right)^{-\alpha}\right\},~~x>0,$$
where $\sigma=\lambda^{1/\alpha}$. Define
\[
Z_i=\left(\frac{X_i}{\sigma}\right)^{\alpha},
\quad i=1,\ldots,n.
\]
Since
$\Prob(Z_i\leqslant z)=\exp(-\lambda\sigma^{-\alpha}z^{-1})
=\exp(-z^{-1})$, the variables $Z_1,\ldots,Z_n$ are
i.i.d.\ with distribution $\text{Fr\'echet}(1,1)$, and
\begin{equation}
	\label{eq:standardization}
	\log(X_i)=\log(\sigma)+\frac{\log(Z_i)}{\alpha}.
\end{equation}

To make the dependence on the sample explicit, we write
$U_{n,r}(\boldsymbol{X})$, $V_{n,a}(\boldsymbol{X})$,
$\widehat{\alpha}_r(\boldsymbol{X})$, where
$\boldsymbol{X}=(X_1,\ldots,X_n)^\top$ and
$\boldsymbol{Z}=(Z_1,\ldots,Z_n)^\top$. By
\eqref{eq:standardization},
$$|\log(X_i)-\log(X_j)|=\frac{1}{\alpha} \, |\log(Z_i)-\log(Z_j)|,$$
and
the minimum and the maximum of a pair are preserved.
We obtain the following expressions 
$$U_{n,r}(\boldsymbol{X})=\alpha^{-r}U_{n,r}(\boldsymbol{Z}),$$
$$\widehat{\alpha}_r(\boldsymbol{X})
=\alpha\,\widehat{\alpha}_r(\boldsymbol{Z}),$$
and
$$V_{n,a}(\boldsymbol{X})
=\log(\sigma)+\frac{V_{n,a}(\boldsymbol{Z})}{\alpha}.$$

Consider the natural estimator of $\sigma$ following by \eqref{eq:lambda-estimator}, that is, $\widehat{\sigma}_{a,r}
	\coloneqq
	\widehat{\lambda}_{a,r}^{\,1/\widehat{\alpha}_r},$ hence
\begin{equation}
	\label{eq:sigma-estimator}
	\log(\widehat{\sigma}_{a,r})
	=
	V_{n,a}-\frac{\gamma+(1-2a)\log(2)}{\widehat{\alpha}_r}.
\end{equation}
It follows that
\begin{equation}
	\label{eq:pivots1}
	\log\{\widehat{\alpha}_r(\boldsymbol{X})\}-\log(\alpha)
	=
	\log\{\widehat{\alpha}_r(\boldsymbol{Z})\},
\end{equation}
and 
\begin{equation}
	\label{eq:pivots2}
	\alpha\left[\log\{\widehat{\sigma}_{a,r}(\boldsymbol{X})\}
	-\log(\sigma)\right]
	=
	\log\{\widehat{\sigma}_{a,r}(\boldsymbol{Z})\}.
\end{equation}
Therefore, for every $n$, $r>0$ and $a\in\mathbb{R}$,
the joint distribution of
$(\log(\widehat{\alpha}_r)-\log(\alpha),\,
\alpha[\log(\widehat{\sigma}_{a,r})-\log(\sigma)])^\top$
does not depend on $(\alpha,\lambda)^\top$. It coincides
with the distribution of
$(\log(\widehat{\alpha}_r),\log(\widehat{\sigma}_{a,r}))^\top$
computed from a $\text{Fr\'echet}(1,1)$ sample.

\begin{remark}
    The same property does not hold for the error in
$\log(\widehat{\lambda}_{a,r})$. Since
$\log(\widehat{\lambda}_{a,r})
=\widehat{\alpha}_r\log(\widehat{\sigma}_{a,r})$ and
$\log(\lambda)=\alpha\log(\sigma)$,
\[
\log(\widehat{\lambda}_{a,r})-\log(\lambda)
=
\frac{\widehat{\alpha}_r}{\alpha}\,
\alpha\left[\log(\widehat{\sigma}_{a,r})-\log(\sigma)\right]
+
\left(\frac{\widehat{\alpha}_r}{\alpha}-1\right)\log(\lambda),
\]
whose distribution depends on $\lambda$. This is the
reason why $\psi_{a,r}$ in \eqref{eq:psi} contains the
term $\log(\lambda)\phi_r$. Indeed, combining
\eqref{eq:alpha-expansion} and
\eqref{eq:lambda-expansion},
\[
\alpha\left[\log(\widehat{\sigma}_{a,r})-\log(\sigma)\right]
=
\frac{1}{n}\sum_{i=1}^n
\left[\psi_{a,r}(Y_i)-\log(\lambda)\phi_r(Y_i)\right]
+o_p(n^{-1/2}),
\]
and $\psi_{a,r}-\log(\lambda)\phi_r$ is the function
$\psi_{a,r}$ evaluated at $\lambda=1$.
\end{remark}

The asymptotic minimizer of the variance of
$\alpha[\log(\widehat{\sigma}_{a,r})-\log(\sigma)]$ is
$a_{\mathrm{scale}}^*(r,1)$, which does not depend on
the parameters. Moreover, 
$$a_{\mathrm{joint}}^*(r,\lambda)=a_{\mathrm{joint}}^*(r,1), ~~\text{for every}~ \lambda>0.$$

Since, for $u,v\in\mathbb{R}$,
$$a\min\{u,v\}+(1-a)\max\{u,v\}
=(u+v)/2+(1/2-a)|u-v|,$$
the statistic \eqref{eq:Vna} satisfies
$$V_{n,a}=\overline{\log(X)}+\left(\frac{1}{2}-a\right)U_{n,1},$$
where $U_{n,1}$ is given by \eqref{eq:Unr} with $r=1$.
Substituting into \eqref{eq:sigma-estimator} yields

\begin{equation}
	\label{eq:sigma-linear}
	\log(\widehat{\sigma}_{a,r})=\left(\overline{\log(X)}+\frac{U_{n,1}}{2}
	-\frac{\gamma+\log(2)}{\widehat{\alpha}_r}\right)+a \left( \frac{2\log(2)}{\widehat{\alpha}_r}-U_{n,1} \right),
\end{equation}

\begin{remark}
    For $r=1$, \eqref{eq:alpha-estimator} gives
$$\widehat{\alpha}_1=2 \, \frac{\log(2)}{U_{n,1}},$$
which implies
$Q_{n,1}\equiv 0$. In this case
$\widehat{\sigma}_{a,1}$, and hence
$\widehat{\lambda}_{a,1}$, does not depend on $a$.
\end{remark}

Consider independent Monte Carlo samples of size $n$, denoted as $\boldsymbol{Z}^{(m)} = (Z_1^{(m)},\cdots, Z_n^{(m)})^\top $, $m=1,\ldots,M$, from the distribution $\text{Fr\'echet}(1,1)$, and denote by
$\widehat{\alpha}_r^{(m)}$ the corresponding estimates. 
By
\eqref{eq:pivots1} and \eqref{eq:pivots2}, the quantities
$n\,\mathrm{MSE}\{\log(\widehat{\alpha}_r)\}$ and  $n\,\mathrm{MSE}\{\alpha[\log(\widehat{\sigma}_{a,r})
-\log(\sigma)]\}$
 are the same for every
$(\alpha,\lambda)$, and they are approximated by
Monte Carlo averages over these samples. We select
the shape order by
\[
\widetilde{r}_n \in n\,\mathrm{MSE}\{\log(\widehat{\alpha}_r)\} \approx
\underset{r>0}{\arg\min}\;
\frac{n}{M}\sum_{m=1}^M
\left[\log\big(\widehat{\alpha}_r^{(m)}\big)\right]^2,
\]
and then the weight by
\begin{eqnarray}\nonumber 
    \widetilde{a}_n &\in&  n\,\mathrm{MSE}\{\alpha[\log(\widehat{\sigma}_{a,r})
-\log(\sigma)]\}\\
\nonumber &\approx&
\underset{a\in\mathbb{R}}{\arg\min}\;
\frac{n}{M}\sum_{m=1}^M
\left[\left(\overline{\log(X)}^{(m)}+\frac{U_{n,1}^{(m)}}{2}
	-\frac{\gamma+\log(2)}{\widehat{\alpha}_r^{(m)}}\right)
+a \left( \frac{2\log(2)}{\widehat{\alpha}_r^{(m)}}-U_{n,1}^{(m)} \right) \right]^2,
\end{eqnarray}
which has a closed-form solution, whenever
$\widetilde{r}_n\neq 1$, as
$$ \widetilde{a}_n =-\left[\sum_{m=1}^M \left( \frac{2\log(2)}{\widehat{\alpha}_r^{(m)}}-U_{n,1}^{(m)} \right)^2\right]^{-1} \sum_{m=1}^M \left(\overline{\log(X)}^{(m)}+\frac{U_{n,1}^{(m)}}{2}
	-\frac{\gamma+\log(2)}{\widehat{\alpha}_r^{(m)}}\right)\left( \frac{2\log(2)}{\widehat{\alpha}_r^{(m)}}-U_{n,1}^{(m)} \right).$$

The two criteria are the
finite-sample counterparts of \eqref{eq:r-opt} and of
$a_{\mathrm{scale}}^*(r,1)$.

Table~\ref{tab:reference} reports precomputed values of $\widetilde{r}_n$,
$\widetilde{a}_n$ and
$$c_{\widetilde{r}_n}
\coloneqq
2\Gamma(\widetilde{r}_n+1)\sum_{j=1}^{\infty}\frac{(-1)^{j-1}}{j^{\widetilde{r}_n}},$$
for $n=5,\ldots,300$, based on $M=20{,}000$ samples
for each $n$. The minimization with respect to $r$ was performed using Brent's method over the interval $[0.01,3]$. All Monte Carlo results reported in the table were obtained using the R software. With these values, the FPLD estimators become
\begin{equation}\label{eq:est_alpha}
    \widehat{\alpha}
=\left(\frac{c_{\widetilde{r}_n}}{U_{n,\widetilde{r}_n}}\right)^{1/\widetilde{r}_n},
\end{equation}
and
\begin{equation}\label{eq:est_lambda}
    \widehat{\lambda}
=\exp\left\{
\widehat{\alpha}\,V_{n,\widetilde{a}_n}
-\gamma-(1-2\widetilde{a}_n)\log(2)
\right\},
\end{equation}
which are explicit functions of the data once $n$ is
known.

In the next section, we present a comprehensive validation of the proposed reference table, comparing its performance with broader optimization-based approaches and competing estimators.

\begin{table}[htbp]
	\centering
	\caption{Reference table of the tuning parameters
		$(\widetilde{r}_n,\widetilde{a}_n)^\top$ and of the constant
		$c_{\widetilde{r}_n}$, based on $M=20{,}000$
		$\text{Fr\'echet}(1,1)$ samples for each $n$.}
	\label{tab:reference}
	\small
	\setlength{\tabcolsep}{4pt}
	\begin{tabular}{rrrr@{\hspace{1.4em}}rrrr@{\hspace{1.4em}}rrrr}
		\toprule
		$n$ & $\widetilde{r}_n$ & $\widetilde{a}_n$ & $c_{\widetilde{r}_n}$ &
		$n$ & $\widetilde{r}_n$ & $\widetilde{a}_n$ & $c_{\widetilde{r}_n}$ &
		$n$ & $\widetilde{r}_n$ & $\widetilde{a}_n$ & $c_{\widetilde{r}_n}$ \\
		\midrule
		5 & 0.51 & 0.72 & 1.076018 & 19 & 0.27 & 0.77 & 1.008408 & 45 & 0.14 & 0.79 & 0.994479 \\
		6 & 0.52 & 0.75 & 1.079971 & 20 & 0.27 & 0.84 & 1.008408 & 50 & 0.14 & 0.81 & 0.994479 \\
		7 & 0.48 & 0.76 & 1.064702 & 21 & 0.27 & 0.80 & 1.008408 & 60 & 0.09 & 0.82 & 0.993814 \\
		8 & 0.44 & 0.74 & 1.050884 & 22 & 0.26 & 0.82 & 1.006745 & 70 & 0.09 & 0.86 & 0.993814 \\
		9 & 0.42 & 0.77 & 1.044518 & 23 & 0.24 & 0.81 & 1.003707 & 80 & 0.06 & 0.82 & 0.994777 \\
		10 & 0.43 & 0.73 & 1.047656 & 24 & 0.24 & 0.78 & 1.003707 & 90 & 0.03 & 0.81 & 0.996820 \\
		11 & 0.41 & 0.73 & 1.041471 & 25 & 0.24 & 0.77 & 1.003707 & 100 & 0.04 & 0.81 & 0.996016 \\
		12 & 0.38 & 0.77 & 1.032872 & 26 & 0.22 & 0.79 & 1.001057 & 120 & 0.01 & 0.82 & 0.998810 \\
		13 & 0.35 & 0.76 & 1.025093 & 27 & 0.20 & 0.79 & 0.998802 & 140 & 0.01 & 0.83 & 0.998810 \\
		14 & 0.35 & 0.76 & 1.025093 & 28 & 0.21 & 0.82 & 0.999879 & 160 & 0.01 & 0.83 & 0.998810 \\
		15 & 0.32 & 0.74 & 1.018139 & 29 & 0.21 & 0.78 & 0.999879 & 180 & 0.01 & 0.83 & 0.998810 \\
		16 & 0.32 & 0.77 & 1.018139 & 30 & 0.19 & 0.79 & 0.997824 & 200 & 0.01 & 0.83 & 0.998810 \\
		17 & 0.31 & 0.75 & 1.016005 & 35 & 0.17 & 0.83 & 0.996175 & 250 & 0.01 & 0.81 & 0.998810 \\
		18 & 0.30 & 0.78 & 1.013965 & 40 & 0.16 & 0.82 & 0.995504 & 300 & 0.01 & 0.78 & 0.998810 \\
		\bottomrule
	\end{tabular}
\end{table}

\newpage

\section{Numerical investigation}
\label{sec:numerical}

In this section, we present a Monte Carlo simulation study of the estimators $\widehat{\alpha}_r$ and $\widehat{\lambda}_{a,r}$ in
\eqref{eq:est_alpha} and \eqref{eq:est_lambda}. The
simulation study was programmed in the software R. 
We consider $M$ Monte Carlo replications of samples	$X_1^{(m)},\ldots,X_n^{(m)}$ ($m=1,\cdots,M$) from the $\text{Fr\'echet}(\alpha,\lambda)$ distribution with sample sizes $n\in\{10,20,50,100,300\}$.

For a parameter $\theta\in\{\alpha,\lambda\}$ with estimates $\widehat{\theta}^{(1)},\ldots,\widehat{\theta}^{(M)}$, we compute the relative bias (RB), the root mean squared error (RMSE) and the coverage probability (CP),
\begin{gather*}
\mathrm{RB}(\widehat{\theta})
=\frac{1}{M}\sum_{m=1}^{M}
\frac{\widehat{\theta}^{(m)}-\theta}{\theta},
\quad
\mathrm{RMSE}(\widehat{\theta})
=\sqrt{\frac{1}{M}\sum_{m=1}^{M}
\big(\widehat{\theta}^{(m)}-\theta\big)^2},
\quad
\mathrm{CP}(\widehat{\theta})
=\frac{1}{M}\sum_{m=1}^{M}
\mathds{1}_{\big\{\theta\in\mathrm{CI}^{(m)}(\theta)\big\}},
\end{gather*}
where $\mathrm{CI}^{(m)}(\theta)$ is the $95\%$ Wald interval on the logarithmic scale obtained from Theorem~\ref{thm:joint-asymptotic} for the $m$-th sample.
Here, $z_{0.975}$ is the $0.975$ quantile of the standard normal distribution.

In the next subsections, we assess the performance of the FPLD estimator using the reference table, compare it with standard two-step and joint optimization-based tuning procedures, and evaluate its performance against existing estimators from the literature.

\subsection{Performance of the FPLD estimator with the reference table}
\label{sec:sim-reference} 

\begin{figure}[H]
	\centering
	\includegraphics[width=1.0\textwidth]{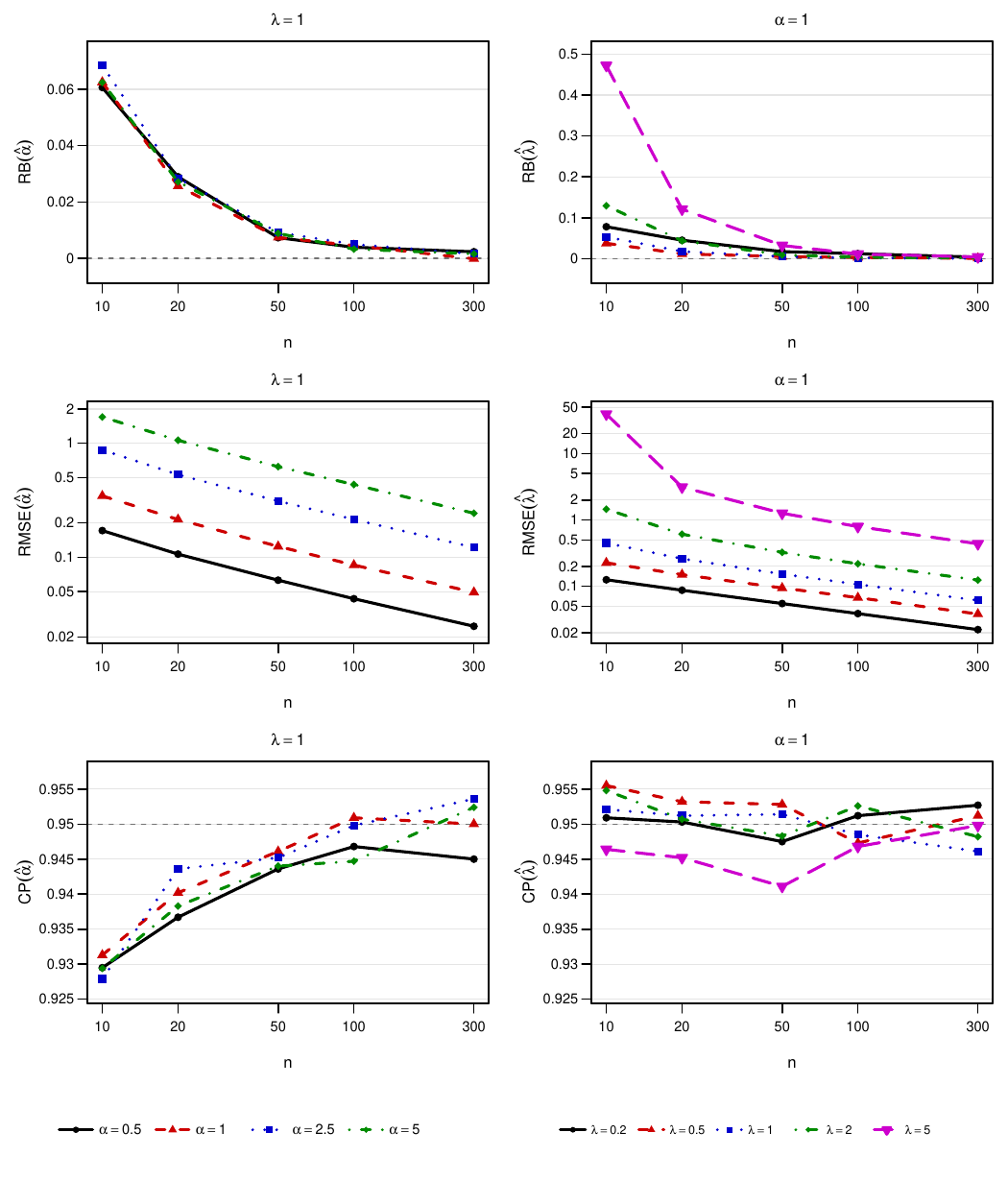}
	\caption{Monte Carlo results for the RB, RMSE		and CP of the estimates of $\alpha\in\{0.5,1,2.5,5\}$ with $\lambda=1$ (left) and of $\lambda\in\{0.2,0.5,1,2,5\}$ with
		$\alpha=1$ (right), with increasing sample size
		$n\in\{10,20,50,100,300\}$ and $(r,a)^\top$ taken from
		Table~\ref{tab:reference}.}
	\label{fig:reference}
\end{figure}

In this subsection, we assess the performance of the FPLD estimator based on $M=10{,}000$ Monte Carlo replications. For the estimation of $\alpha$, we consider the true parameters $\alpha\in\{0.5,1,2.5,5\}$ and $\lambda=1$. For the estimation of $\lambda$, we consider the true parameters $\lambda\in\{0.2,0.5,1,2,5\}$ and $\alpha=1$. The tuning parameters of the FPLD estimator are taken from Table~\ref{tab:reference}. Figure~\ref{fig:reference} displays the RB, RMSE and CP of $\widehat{\alpha}_{\widetilde{r}_n}$ and
$\widehat{\lambda}_{\widetilde{a}_n,\widetilde{r}_n}$.
When the sample size grows, the RB decays to zero and the CP converges to the nominal value of 95\%, for every parameter configuration studied. However, the RMSE is more affected by the high values of the real parameters.

\subsection{Reference table versus optimization-based tuning}

In this subsection, we compare the selection of the tuning pair $(r,a)^\top$ based on the reference table (Table~\ref{tab:reference}) and optimization-based criteria. Both two-step and joint optimization approaches are considered. We generate $M=1{,}000$ Monte Carlo samples from the $\text{Fr\'echet}(\alpha,\lambda)$ distribution, with $(\alpha,\lambda)^\top\in\{(0.5,5)^\top,(2.5,0.2)^\top,(5,2)^\top\}$. 

For each replication, the pair $(r,a)^\top$ is selected using grid search, Brent's method (applied to the profile criterion in the joint optimization case), BFGS, L-BFGS-B, and \texttt{nlminb}. For the joint criterion, we additionally consider the Nelder--Mead algorithm. All optimization methods are initialized at $(r,a)^\top=(1,0.5)^\top$. The resulting pair $(r,a)^\top$ is compared with the reference value $(\widetilde{r},\widetilde{a})^\top$ from Table~\ref{tab:reference} using the squared Euclidean distance 
$$d^2=\left\|(\widetilde{r},\widetilde{a})^\top-(r,a)^\top\right\|^2,$$
and the average computational time (CT) required by each method is also recorded.

\begin{figure}[H]
    \centering
\includegraphics[width=1.0\linewidth]{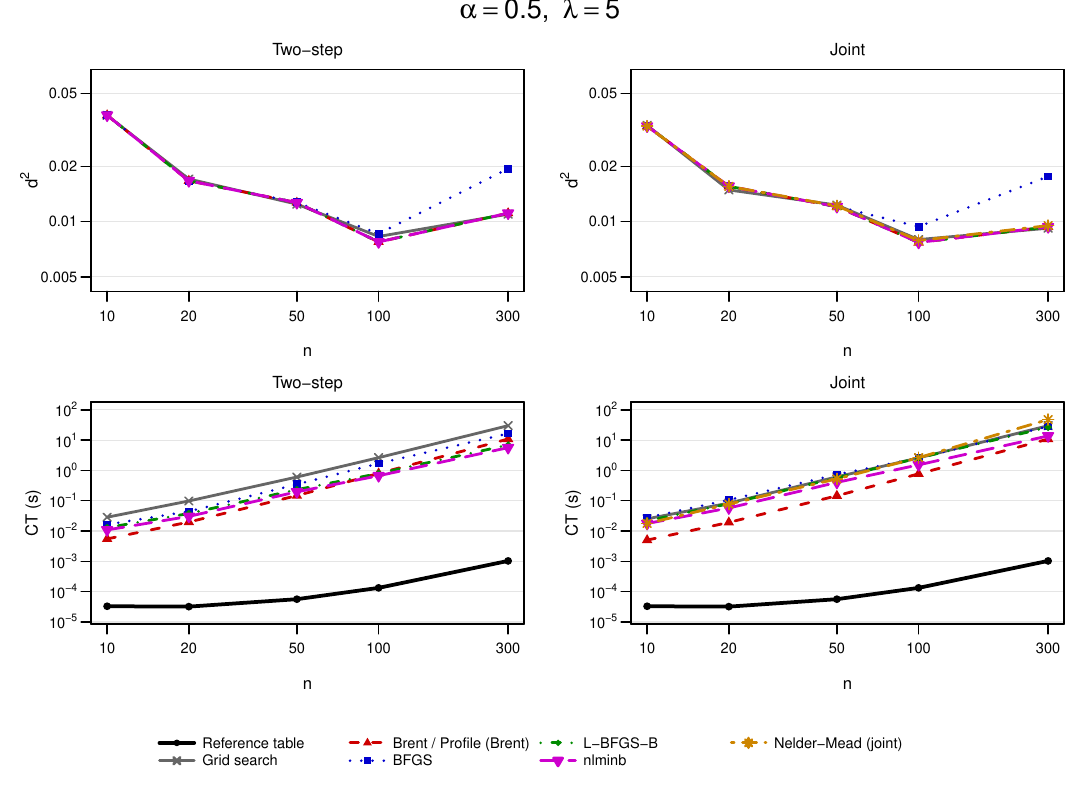}
    \caption{Monte Carlo results for the squared distance $d^2$ and computational time (CT) of tuning-parameter selection under different optimization methods, with $\alpha=0.5$, $\lambda=1$, and varying sample sizes $n\in\{10,20,50,100,300\}$.}
    \label{fig:sim21}
\end{figure}

\begin{figure}[H]
    \centering
\includegraphics[width=1.0\linewidth]{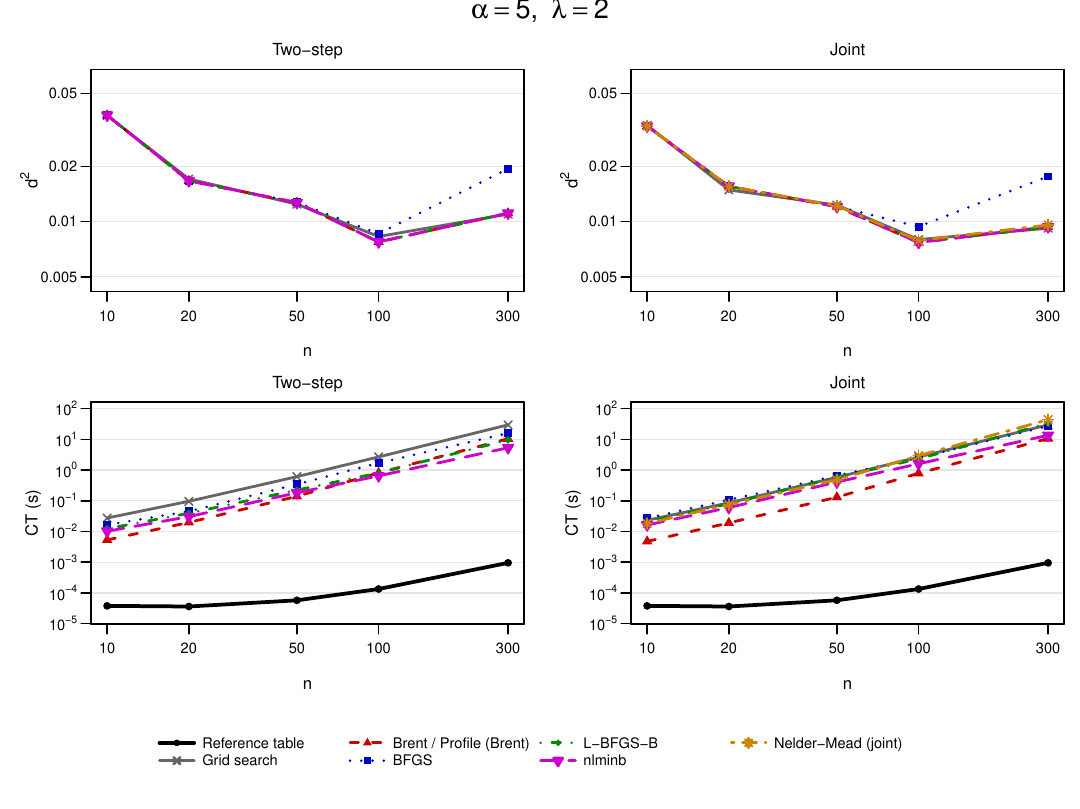}
    \caption{Monte Carlo results for the squared distance $d^2$ and computational time (CT) of tuning-parameter selection under different optimization methods, with $\alpha=5$, $\lambda=2$, and varying sample sizes $n\in\{10,20,50,100,300\}$.}
    \label{fig:sim22}
\end{figure}

\begin{figure}[H]
    \centering
\includegraphics[width=1.0\linewidth]{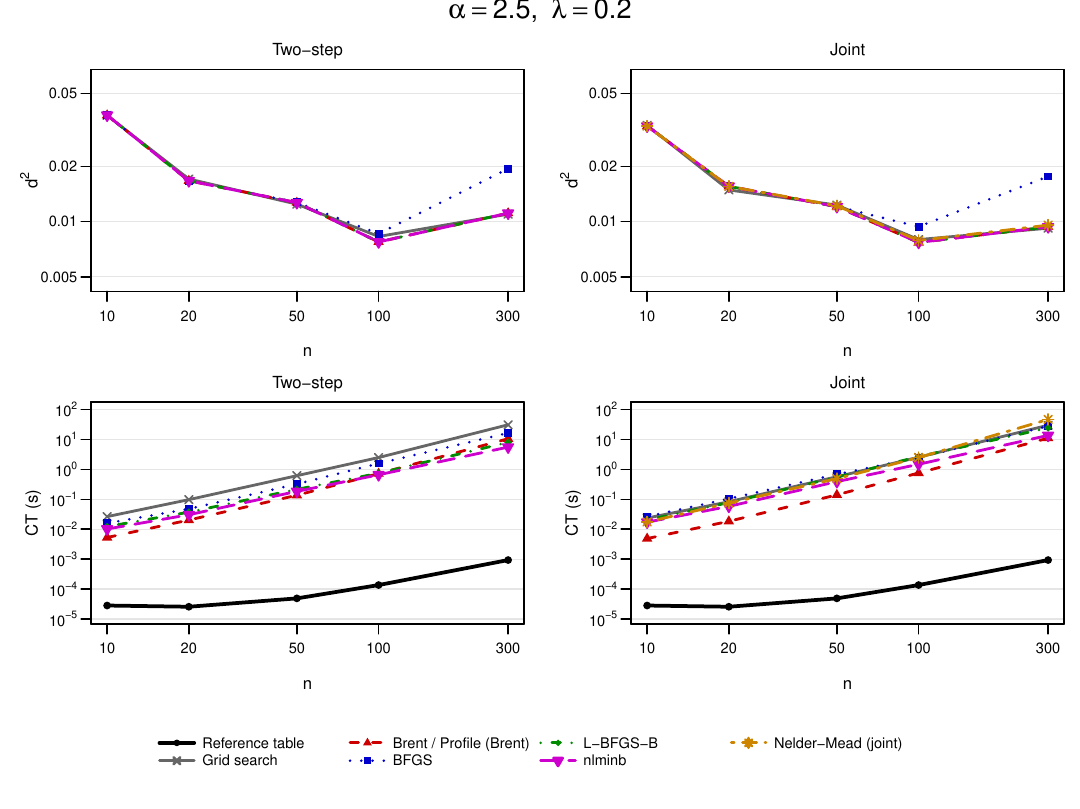}
    \caption{Monte Carlo results for the squared distance $d^2$ and computational time (CT) of tuning-parameter selection under different optimization methods, with $\alpha=2.5$, $\lambda=02$, and varying sample sizes $n\in\{10,20,50,100,300\}$.}
    \label{fig:sim23}
\end{figure}

Figures \ref{fig:sim21}--\ref{fig:sim23} show that the optimized values are very close to those provided by the reference table under all scenarios considered, while the reference-table approach requires substantially less computational time to select the tuning parameters.

\subsection{Comparison with existing estimators}

\begin{figure}[H]
	\centering
	\includegraphics[width=\textwidth]{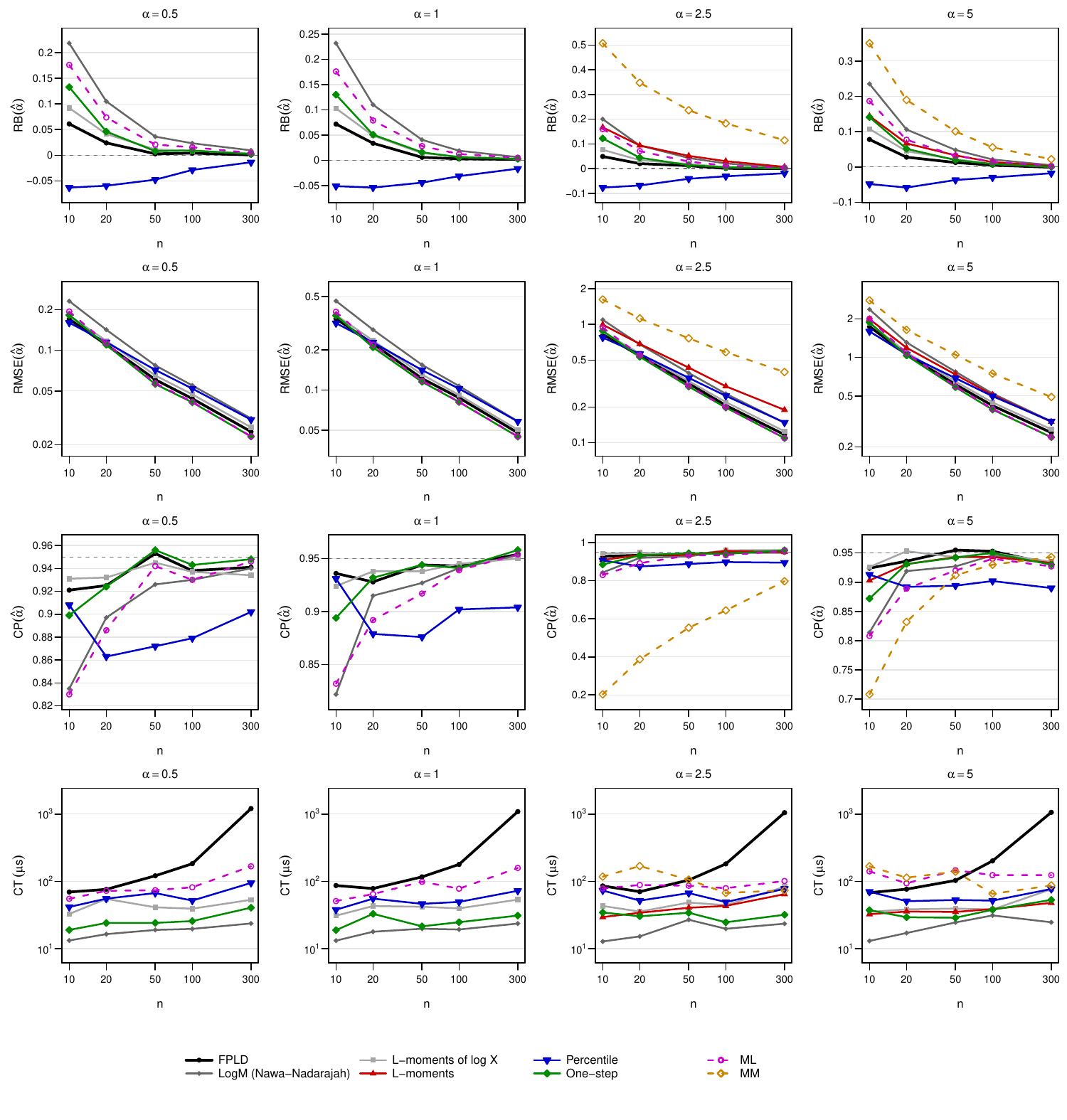}
	\caption{Monte Carlo results for the RB, RMSE, CP and CT of the estimators of $\alpha$, with
		increasing sample size $n\in\{10,20,50,100,300\}$, varying
		$\alpha\in\{0.5,1,2.5,5\}$, and $\lambda=1$. CP of the 95\% Wald (FPLD)
		and parametric bootstrap (other estimators) intervals.}
	\label{fig:lit-alpha}
\end{figure}

\begin{figure}[H]
	\centering
	\includegraphics[width=\textwidth]{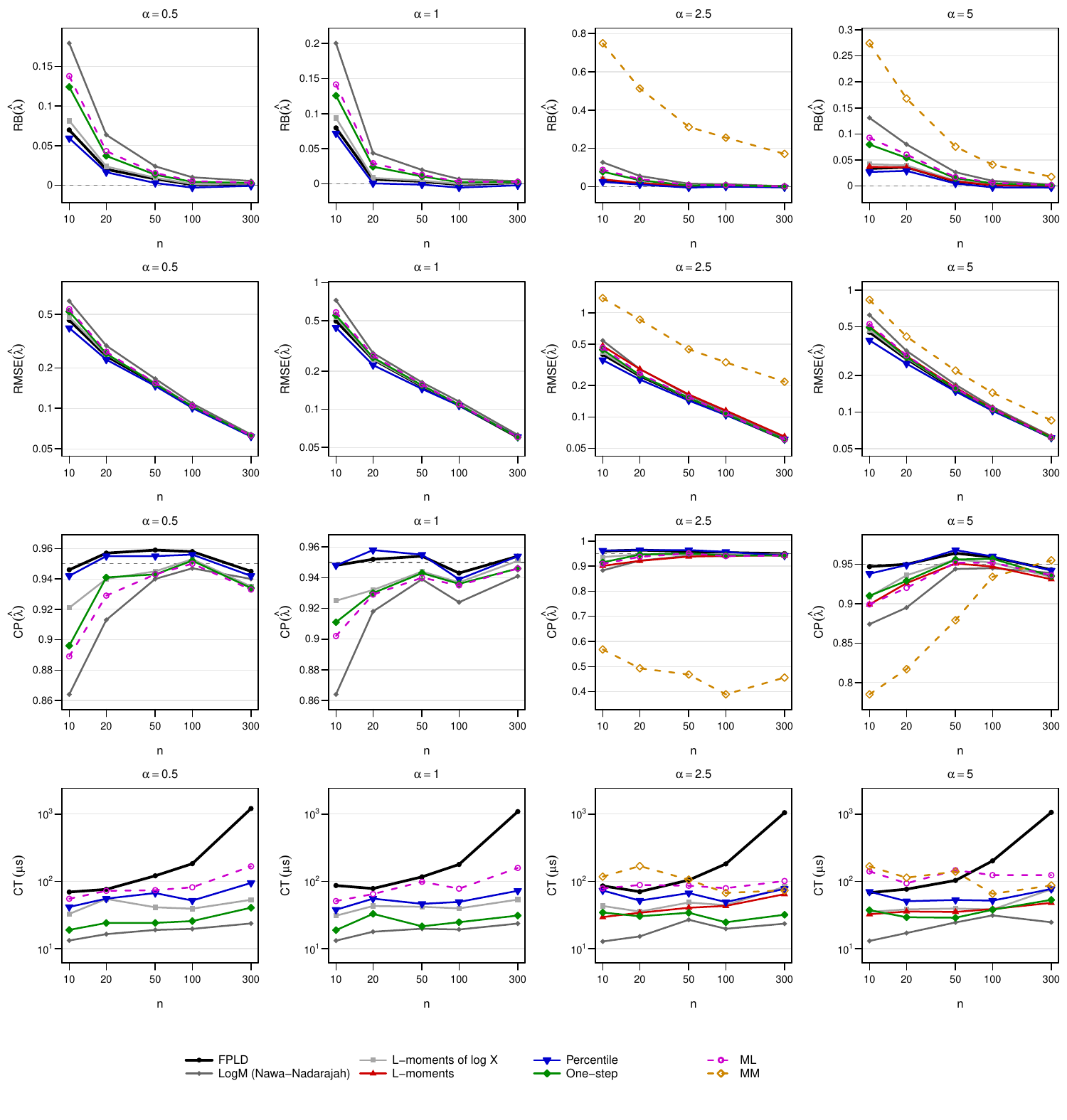}
	\caption{Monte Carlo results for the RB, RMSE, CP and CT of the estimators of $\lambda=1$, with
		increasing sample size $n\in\{10,20,50,100,300\}$ and varying
		$\alpha\in\{0.5,1,2.5,5\}$. CP of the 95\% Wald (FPLD) and parametric
		bootstrap (other estimators) intervals.}
	\label{fig:lit-lambda-alpha}
\end{figure}

\begin{figure}[H]
	\centering
	\includegraphics[width=\textwidth]{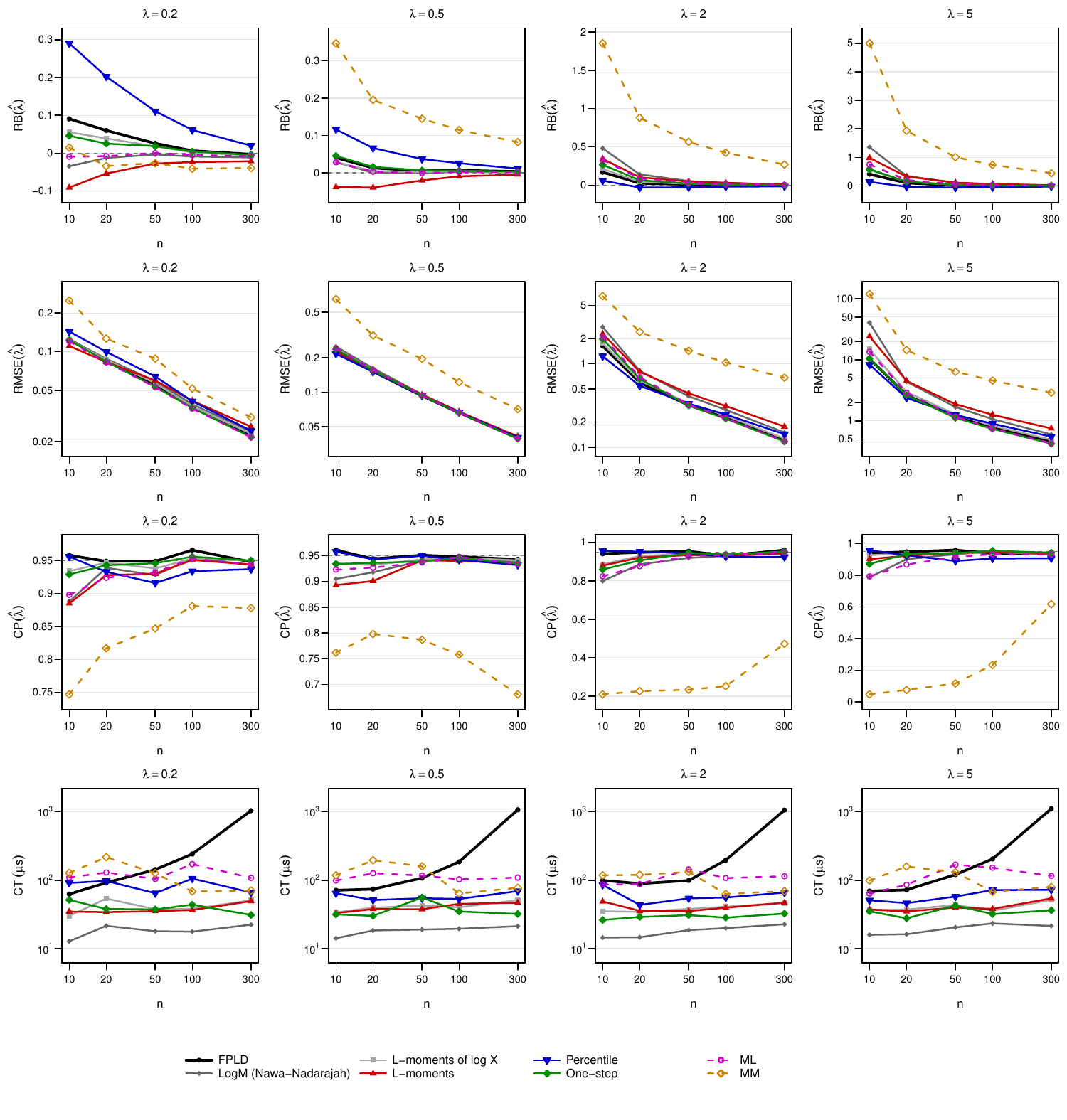}
	\caption{Monte Carlo results for the RB, RMSE, CP and CT of the estimators of
		$\lambda\in\{0.2,0.5,2,5\}$, with increasing sample size
		$n\in\{10,20,50,100,300\}$ and $\alpha=2.5$. CP of the 95\% Wald (FPLD)
		and parametric bootstrap (other estimators) intervals.}
	\label{fig:lit-lambda-lambda}
\end{figure}

In this subsection, we compare FPLD with its special cases, the logarithmic moment
\citep{NawaNadarajah2025} and $L$-moment of $\log X$ estimators, and with the $L$-moment, percentile, ML, moment \citep{MalekiDeiri2017,RamosEtAl2020} and one-step \citep{LeeHongKim2025} estimators. 
Figures \ref{fig:lit-alpha}--\ref{fig:lit-lambda-lambda} display the RB, RMSE, CP, and CT of the estimates for different parameter scenarios. 
In small samples, FPLD estimates $\alpha$ with less bias than the likelihood- and moment-based estimators and has near-nominal coverage. For large sample size $n$, its RMSE is close to that of ML, at a higher computational cost.

\section{Concluding remarks}
\label{sec:conclusion}

This paper develops a class of closed-form estimators
for the shape and scale parameters of the Fr\'echet
distribution. The construction is based on the
logistic distribution of differences between
independent logarithmic observations. This property
eliminates the scale parameter in the estimation of
the shape parameter and leads to a family of
estimators indexed by $r>0$.

A second family of estimators is obtained by using
a weighted combination of the minimum and maximum
logarithmic observations. The resulting scale
estimator is indexed by $a\in\mathbb{R}$ and uses
the shape estimator as a plug-in estimator.
Both estimators are available in closed form for all
positive values of the Fr\'echet parameters.

The asymptotic properties were derived through
Hoeffding decompositions and the delta method.
In particular, asymptotic linear representations
were obtained for the logarithms of both estimators,
which led to their joint asymptotic normality.
The corresponding covariance matrix provides a
basis for studying the efficiency of the proposed
class.


The particular case $(a,r)^\top=(1/2,2)^\top$ is asymptotically
equivalent to the logarithmic moment estimators of
\citet{NawaNadarajah2025}. The more general class
allows other choices of the tuning parameters and
therefore provides a framework for investigating
alternative estimation procedures.

We conducted an extensive numerical investigation of the new closed-form estimator, examining the impact of the proposed reference table for selecting the tuning parameters, comparing this approach with optimization-based tuning procedures, and evaluating the FPLD estimator's performance against competitors in the literature.



\vspace*{-0.15cm}

\section*{Declarations}

\paragraph*{Ethics Approval}
Not applicable.



\paragraph*{Disclosure statement}
There are no conflicts of interest to disclose.

\paragraph*{Author Contributions Statement}
All authors contributed equally to the conception and design of the study, data analysis, interpretation of the results, manuscript preparation, and revision. All authors read and approved the final version of the manuscript.

\paragraph*{Data availability}
No data were used in this study.

{

}


\end{document}